\documentclass[11pt,a4paper]{amsart}
\usepackage[T1]{fontenc}
\usepackage{lmodern}
\usepackage[margin=32mm]{geometry}
\usepackage{amssymb}
\usepackage{booktabs}
\usepackage{float}
\usepackage[hidelinks]{hyperref}
\hypersetup{%
  pdftitle={Counterexamples to the Alon--Friedland--Kalai conjecture},
  pdfauthor={Bo Ning}}
\newtheorem{theorem}{Theorem}
\newtheorem{conjecture}{Conjecture}
\newcommand{\Z}{\mathbb Z}

\newtheorem{claim}{Claim}
\newenvironment{claimproof}[1]
  {\begin{proof}[Proof of Claim~#1]}
  {\end{proof}}

\title[Counterexamples to the Alon--Friedland--Kalai conjecture]{%
  Counterexamples to the Alon--Friedland--Kalai conjecture}

\author{Bo Ning}
\address{College of Cryptology and Cyber Science and College of Computer Science,
Nankai University, Tianjin 300350, China}
\email{bo.ning@nankai.edu.cn}
\thanks{The author is partially supported by the National Natural Science
Foundation of China (Grant No.~12371350) and the Fundamental Research Funds
for the Central Universities, Nankai University (Grant No.~63243151).}

\begin{document}
\begin{abstract}
Alon, Friedland and Kalai conjectured that for each positive integer
$k$, every loopless multigraph of order $n\geq 3$ with more than
$(k-1)n$ edges contains a subgraph with at least one edge and all
degrees divisible by $k$. For $k=6$, we give a loopless multigraph
counterexample with $265$ vertices and $1326$ edges, as well as
explicit simple bipartite counterexamples. For each fixed
$k\geq 3$, a zero-sumfree sequence of length greater than $r(k-1)$ in
$(\Z/k\Z)^r$ yields a simple bipartite counterexample. Recently, Gao, Geroldinger, Wang
and Zeng disproved the van Emde Boas--Kruyswijk conjecture on the
Davenport constant. Our examples use zero-sumfree
sequence in $(\Z/6\Z)^{15}$ obtained by specializing their construction.
\end{abstract}
\maketitle

\section{Introduction}

The Berge--Sauer Conjecture (see Erd\H{o}s \cite[p.~11]{Erdos1975})
states that every simple $4$-regular graph contains a $3$-regular
subgraph, and Bondy and Murty listed the conjecture as Problem~3
among the fifty unsolved problems in \cite[Appendix~IV, p.~246]{BM1976}. Chv\'atal, Fleischner,
Sheehan and Thomassen \cite{CFST} proved the conjecture for simple
$4$-regular graphs of cyclic edge-connectivity at least $10$.
Tashkinov \cite[Theorem~1]{Tashkinov}
announced a proof of the Berge--Sauer conjecture in 1982 and published
the full proof in 1984 \cite[Theorem~1.1]{Tashkinov84}. Zhang \cite{Zhang}
gave another proof in 1985.

In 1984, Alon, Friedland and Kalai gave a short algebraic proof of
the following result for loopless multigraphs. The added edge joins
two distinct vertices of the original graph and may be parallel to
an existing edge.

\begin{theorem}[Alon, Friedland and Kalai {\cite[p.~92]{AFK-cubic}}]
\label{thm:one-edge}
Every $4$-regular graph plus an edge contains a $3$-regular subgraph.
\end{theorem}

Doubling each edge of a triangle gives a $4$-regular multigraph,
as in Alon, Friedland and Kalai \cite[p.~92]{AFK-cubic}.
A $3$-regular subgraph would have even order and hence would consist
of two vertices joined by three parallel edges. Every pair in the
doubled triangle has only two edges, so the extra edge in
Theorem~\ref{thm:one-edge} is necessary for loopless multigraphs.

The idea behind the elegant proof of Alon, Friedland and Kalai
\cite[p.~93]{AFK-cubic} is to apply Chevalley's theorem to quadratic
equations over $\mathbb F_3$. Let $G$ be the augmented multigraph
on $n$ vertices. They assign a variable $x_e$ to each edge $e$
and impose $\sum_{e\ni v}x_e^2=0$ for each vertex $v$. The degrees of the $n$
quadratics sum to $2n$, less than the number $2n+1$ of variables.
Since the zero vector is a solution, Chevalley's theorem gives a
nonzero solution. Every nonzero square in $\mathbb F_3$ equals $1$.
Thus the edges with $x_e\ne 0$ and their endpoints form a nonempty
subgraph whose degrees are positive multiples of $3$ and at most $5$.
This subgraph is $3$-regular. Alon \cite[Theorem~6.1]{AlonCN} later
deduced the result from the Combinatorial Nullstellensatz by taking $p=3$.

Alon, Friedland and Kalai \cite{AFK} also studied $r$-regular
subgraphs of almost regular graphs. For
integers $k<s$, a graph has type $(k,s)$ if its degrees lie in
$[k,s]$ and at least one exceeds $k$. Part~(i) below extends
Theorem~\ref{thm:one-edge}, since it applies to the augmented
graph of type $(4,5)$ with $k=4$ and $q=r=3$.

\begin{samepage}
\begin{theorem}[Alon, Friedland and Kalai {\cite[Theorems~4.1 and~4.3]{AFK}}]
\label{thm:almost-regular}
Let $r\in\Z_{>0}$.
\begin{enumerate}
\item Let $G$ have type $(k,k+1)$. If a prime power
$q$ satisfies $q\geq r$, $q\equiv r\pmod{2}$ and $k\geq 2q-2$, then
$G$ contains an $r$-regular subgraph.
\item Let $q$ be a prime power with $q\geq r$ and $q\equiv r\pmod{2}$.
Every simple graph $G$ of maximal degree $\Delta\geq 2q-2$ and average
degree $d>\frac{2q-2}{2q-1}(\Delta+1)$ contains an $r$-regular subgraph.
\end{enumerate}
\end{theorem}
\end{samepage}

For a positive integer $k$, a graph is \emph{$k$-divisible} if all
its degrees are divisible by $k$. Let $f(n,k)$ be the maximum size of
a loopless multigraph of order $n$ with no nontrivial $k$-divisible
subgraph, where nontrivial means having at least one edge. Since $k$
parallel edges form a $k$-divisible subgraph, each pair of vertices
is joined by at most $k-1$ edges in such a multigraph. In particular,
$f(n,k)\leq(k-1)\binom{n}{2}$.

Alon, Friedland and Kalai proposed the following conjecture, which
would extend their analogue of the Berge--Sauer conjecture with
one added edge (Theorem~\ref{thm:one-edge}) to degree divisibility
by arbitrary positive integers.

\begin{conjecture}[Alon, Friedland and Kalai {\cite[Conjecture~3.7]{AFK}}]
\label{conj:graph}
Let $k$ be a positive integer and let $G$ be a loopless multigraph
of order $n\geq 3$. If $G$ has more than $(k-1)n$ edges, then it
contains a nontrivial $k$-divisible subgraph.
Equivalently, $f(n,k)\leq (k-1)n$ for all $n\geq 3$ and $k\geq 1$.
\end{conjecture}

For $n\geq 3$, the augmented graph in Theorem~\ref{thm:one-edge} has
$2n+1$ edges and maximum degree at most $5$. The conjectured bound
at $k=3$ would give a nontrivial $3$-divisible subgraph, which is $3$-regular
after isolated vertices are deleted. For $n=2$, three parallel edges
give the required subgraph.

For prime powers $q$ and $n\geq 3$, Alon, Friedland and Kalai
\cite[Theorem~3.1, Proposition~3.2(ii) and Remark~3.6]{AFK} proved
that $f(n,q)=(q-1)n$ for odd $q$ and $f(n,q)=(q-1)n-q/2$ for even $q$.
They also proved that a bipartite multigraph of order $n$ with no
nontrivial $q$-divisible subgraph has at most $(q-1)(n-1)$ edges.
For $k\geq 2$, let $q$ be the least prime power at least $k$.
Hasanvand \cite[arXiv v2, Theorem~6.8]{Hasanvand} proved that a loopless
multigraph of order $n$ has a nontrivial bipartite $k$-divisible
subgraph if its size exceeds $(2q-\tfrac{5}{2})(n-1)$. For a bipartite
multigraph, the case $t=1$ of the same theorem shows that more than
$(q-1)(n-1)$ edges suffice.
For $k\geq 2$, Berthe et al.\ \cite[arXiv v2, Lemma~5]{Berthe} proved
that a simple graph of order $n$ with no nontrivial $k$-divisible
subgraph has size at most $(p(3k/2)-1)n$, and at most $(p(k)-1)n$
if $k$ is odd, where $p(x)$ is the least prime at least $x$.
Botler, Colucci and Kohayakawa \cite[Lemma~3]{BCK} had shown that
such simple graphs have fewer than $(24k-12)n$ edges.

We prove the following theorem, which aims to understand the connection between Conjecture 1 and Conjecture 2.
\begin{theorem}\label{thm:examples}
For every integer $t\geq 1$, the following graphs exist, each with no
nontrivial $6$-divisible subgraph.
\begin{enumerate}
\item A loopless multigraph of order $44t+1$ and size $221t$.
\item A simple graph of order $471t+1$ and size $2356t$.
\item A simple bipartite graph of order $547t+1$ and size $2736t$.
\end{enumerate}
\end{theorem}

For each graph in Theorem~\ref{thm:examples}, the difference between
its size and five times its order is $t-5$. Thus each graph is a
counterexample to Conjecture~\ref{conj:graph} at $k=6$ when $t\geq 6$.
At $t=6$, the three counterexamples have orders $265$, $2827$ and
$3283$ and sizes $1326$, $14136$ and $16416$, respectively. Since the
conjecture holds for $k=1$ and for the prime powers $2,3,4,5$, the
least modulus for which it fails is $6$.

For $t=1$, the graph in Theorem~\ref{thm:examples}(iii) has $548$
vertices and $2736$ edges. Since $2736>5(548-1)$, the bipartite
prime-power bound $(q-1)(n-1)$ cannot be extended to modulus $6$.

The Davenport constant is a basic invariant in combinatorial number
theory. For a finite abelian group $A$, the Davenport constant $D(A)$
is the least positive integer $m$ such that every sequence of length
$m$ in $A$ has a nonempty zero-sum subsequence. Gao and Geroldinger
\cite[p.~338]{GaoGeroldingerSurvey} recall Davenport's observation that
if $A$ is the ideal class group of a number field, then $D(A)$ is
``the maximal number of prime ideals'' in the factorisation of $(a)$
as $a$ ranges over the irreducible elements of the ring of integers,
counting prime ideals with multiplicity. The equality suggested by
van Emde Boas and Kruyswijk \cite[\S12, p.~31]{vEBK} for $\Z_k^r$,
where $\Z_k=\Z/k\Z$, is a classical conjecture in zero-sum theory.

\begin{conjecture}[van Emde Boas and Kruyswijk]
\label{conj:davenport}
For all positive integers $k$ and $r$, we have
$D(\Z_k^r)=r(k-1)+1$.
\end{conjecture}

Alon, Friedland and Kalai \cite[Conjecture~A.5, p.~90]{AFK} stated the
upper bound in Conjecture~\ref{conj:davenport} in terms of integer
vectors and noted that it implies Conjecture~\ref{conj:graph} by
taking unsigned incidence columns. Clark \cite[Theorem~3.12(a) and
Remark~3.13]{Clark} formulated this implication in terms of the
Davenport constant. We prove the converse for each $k\geq3$, even
when Conjecture~\ref{conj:graph} is restricted to simple bipartite graphs.

\begin{theorem}\label{thm:equivalence}
Let $k\geq 3$ be an integer. Then the following are equivalent.
\begin{enumerate}
\item $D(\Z_k^r)=r(k-1)+1$ for every positive integer $r$.
\item Every loopless multigraph on $n\geq 3$ vertices with more than
      $(k-1)n$ edges contains a nontrivial $k$-divisible subgraph.
\item Every simple bipartite graph on $n\geq 3$ vertices with more than
      $(k-1)n$ edges contains a nontrivial $k$-divisible subgraph.
\end{enumerate}
\end{theorem}

Kruyswijk (see van Emde Boas \cite[\S0, pp.~1--2]{vEBReportII})
and Olson \cite{OlsonI,OlsonII} independently proved the equality in
Conjecture~\ref{conj:davenport} when $k$ is a prime power or $r\leq 2$.
By a theorem of Alon and Dubiner \cite[Theorem~1.1]{AlonDubiner}, we
have $D(\Z_k^r)=O_r(k)$. Girard \cite[Theorem~1]{Girard} proved that
$D(\Z_k^r)/k\to r$ as $k\to\infty$ for each fixed $r$.
Pop, Rad and \c{T}urca\c{s} \cite[Corollary~C]{PopRadTurcas} proved
$D(\Z_k^3)=3k-2$ for $k=mp^a$, where $m\in\{2,3,4\}$, $p$ is prime,
$p\nmid m$ and $a$ is a nonnegative integer.
For $k\geq 2$ and $r\geq 1$, Han and Zhang
\cite[Theorem~1.1]{HanZhang} obtained $D(\Z_k^r)<4.86rk$, and
Wang \cite[Theorem~6.6]{WangDavenport} proved $D(\Z_k^r)\leq(16/5)rk$.

Gao, Geroldinger, Wang and Zeng \cite[Theorem~1.1]{GGWZ-v4} disproved
Conjecture~\ref{conj:davenport}. If $k$ has at least two distinct prime
divisors and $8\nmid k$, then for every $r\geq 1$,
\[
D(\Z_k^r)\geq r(k-1)+1+\left\lfloor\frac{r-1}{R_k-1}\right\rfloor,
\]
where $R_k=120k^2-325k+182$. Thus $D(\Z_k^r)>r(k-1)+1$
for $r\geq R_k$. Theorem~\ref{thm:equivalence} therefore gives
a simple bipartite counterexample to Conjecture~\ref{conj:graph}
for each such $k$. For $k=6$, Gao, Geroldinger, Wang and Zeng
\cite[Remark at the end of \S3]{GGWZ-v3} give the stronger lower bound
$D(\Z_6^r)\geq5r+1+\lfloor(r-1)/8\rfloor$ for every $r\geq1$.
The same authors \cite[Theorem~1.2]{GGWZ-v4} proved that, for each
fixed $r\geq3$, the equality $D(\Z_k^r)=r(k-1)+1$ holds for all
sufficiently large $k$.

All graphs are finite, undirected and loopless. Parallel edges are
permitted unless the graph is simple. For a graph $G$, let $V(G)$ be
its vertex set and $E(G)$ its edge set, with parallel edges treated
as distinct elements of $E(G)$. We write $v(G)=|V(G)|$ and
$e(G)=|E(G)|$ for the order and size of $G$, respectively. For
$x\in V(G)$, the degree $d_G(x)$ is the number of edges of $G$
incident with $x$.

Section~\ref{sec:sketch} outlines the proof and the constructions.
We prove Theorem~\ref{thm:equivalence} in Section~\ref{sec:sequences}.
In Section~\ref{sec:examples}, we prove Theorem~\ref{thm:examples}
and give bounds on $f(n,6)$.

\section{Sketch of the proof and main ideas}\label{sec:sketch}

A sequence is \emph{zero-sumfree} if it has no nonempty zero-sum
subsequence. Taking $k-1$ copies of each unit vector in $\Z_k^r$ shows
that $D(\Z_k^r)\geq r(k-1)+1$. A counterexample to the Davenport
equality thus supplies a zero-sumfree sequence of length
$m>r(k-1)$.

For a graph $G$, reducing the degree vector of a spanning subgraph
modulo $k$ gives the sum of the unsigned incidence columns indexed by
its edges in $\Z_k^{v(G)}$. For $k\geq 2$, each column has exactly two
nonzero entries, both equal to $1$. Van Emde Boas
\cite[\S7, Proposition~7.6]{vEBReportII} used this correspondence for
prime-power moduli. When $k$ is even, reduction modulo $2$ is
well-defined on $\Z_k$, and the columns lie in the kernel of the
coordinate-sum map to $\Z_2$. Alon, Friedland and Kalai
\cite[Corollary~2.2 and proof of Theorem~3.1]{AFK} used this parity
property for even prime powers. Clark
\cite[author's version, proof of Theorem~3.12(a), equation~(9)]{Clark}
gave the subgroup formulation.

In the construction for Theorem~\ref{thm:equivalence}, we represent
each term occurrence by the edges of a tree on new vertices together
with its edges to coordinate and auxiliary vertices. Each tree vertex
has degree $k$ in the resulting graph. A $k$-divisible subgraph that
uses any edge representing an occurrence must contain every edge
representing it. The residues at the coordinate vertices record the
sum of the selected terms.

A term represented by a tree on $s$ new vertices contributes
$(k-1)s+1$ edges, including the edges to coordinate and auxiliary
vertices. Each copy of the sequence contributes $m-(k-1)r$ to
$e(G)-(k-1)v(G)$ before the auxiliary vertices of the resulting
graph $G$ are counted. We take copies on disjoint coordinate sets
and share the auxiliary vertices between the copies.

The explicit examples use a $76$-term sequence in $\Z_6^{15}$ obtained
by specialising the construction of Gao, Geroldinger, Wang and Zeng
\cite[\S3]{GGWZ-v3}. In the multigraph construction, the $35$ unit-vector
occurrences and the $27$ occurrences that are sums of two distinct
unit vectors are represented by single edges. The change of coordinates
fixes these terms. Under the same rule for choosing the respective
paths, it reduces the total number of path vertices for the other $14$
occurrences from $38$ to $29$ per copy. The simple and simple bipartite
constructions use paths and stars, respectively.

\section{From sequences to graphs}\label{sec:sequences}

Let $S$ be a zero-sumfree sequence of length $m$ in $\Z_k^r$. Use
coordinate vertices $x_1,\ldots,x_r$ and a disjoint set $Z$ of
auxiliary vertices. Together these vertices are called terminals.
To represent an occurrence of a term $a=(a_1,\ldots,a_r)$, take a
tree $T$ on new vertices and add edges from $T$ to the terminals.
Require that each vertex of $T$ has degree $k$ in the resulting graph
and that the number of edges from $T$ to $x_i$ has residue class $a_i$
in $\Z_k$ for each $i$. The edge set representing the occurrence
consists of the edges of $T$ and these added edges. We may also use a
single edge between two distinct terminals if it gives the required
residues at the coordinate vertices. The trees have pairwise disjoint
vertex sets, and distinct occurrences have disjoint representing
edge sets. Parallel edges are counted separately. Let $G$ consist of
all the representing edges and their endpoints, together with all
the terminals.

Let $H$ be a $k$-divisible spanning subgraph of $G$. Any subgraph
may be made spanning by adding isolated vertices. If $H$ contains
an edge incident with a vertex of a representing tree $T$, it contains
all $k$ edges at that vertex. Since $T$ is connected, $H$ then contains
all edges representing that occurrence. Thus each representing edge
set, including a single-edge set, is either contained in $E(H)$ or
disjoint from it. Select each position in the sequence whose
representing edge set is contained in $E(H)$. The $i$th coordinate
of the sum of the terms at these positions is the residue class of
$d_H(x_i)$ in $\Z_k$, so the sum is zero. Since $S$ is zero-sumfree,
no position is selected and $E(H)=\varnothing$.

A tree on $s$ vertices contributes $s-1$ tree edges and
$ks-2(s-1)$ edges to terminals. It thus contributes $(k-1)s+1$
edges and $s$ vertices outside the terminals. A single edge
between terminals gives the same count with $s=0$. Summing over
the terms gives
\begin{equation}\label{eq:count}
 e(G)-(k-1)v(G)=m-(k-1)(r+|Z|).
\end{equation}

\begin{proof}[Proof of Theorem~\ref{thm:equivalence}]
\begin{samepage}
Assume (i) and let $G$ be as in (ii). We list one unsigned incidence
column for each edge of $G$, counting the parallel edges separately.
Since $e(G)\geq (k-1)n+1$, some nonempty subsequence sums to zero
in $\Z_k^n$ by (i). The corresponding edges form a nontrivial
$k$-divisible subgraph. Thus (i) implies (ii), which implies (iii).
\par
\end{samepage}

Suppose that (iii) holds and (i) fails. By the lower bound in
Section~\ref{sec:sketch}, there is a zero-sumfree sequence $S$ in
$\Z_k^r$ of length $m>(k-1)r$ for some $r\geq 1$. For a positive
integer $t$, take $t$ copies of $S$ on disjoint coordinate blocks of
$\Z_k^{rt}$. Their concatenation is zero-sumfree, since a nonempty
zero-sum subsequence would give a nonempty zero-sum subsequence of
$S$ in at least one block. We use $rt$ coordinate vertices
$x_1,\ldots,x_{rt}$ and a common set $Z$ of $k-1$ auxiliary vertices.

For each occurrence in the concatenated sequence, let
$a_1,\ldots,a_{rt}$ be the least nonnegative representatives of its
coordinates and put $b=\sum_{i=1}^{rt}a_i$. Since the term is nonzero,
we have $b\geq 1$. We take a path on $b$ new vertices, subdivide
each edge once, and attach new leaves to its original vertices so
that each original vertex has degree $k$. This gives
$kb-2(b-1)=(k-2)b+2\geq b$ leaves. We join each $x_i$ to $a_i$
leaves, using $b$ distinct leaves in total. Each leaf and each
subdivision vertex now has degree $1$ or $2$. Since $|Z|=k-1$, we
can give each such vertex degree $k$ by joining it to enough
distinct vertices of $Z$. The path, subdivision vertices and leaves
are new for each occurrence. The resulting tree has exactly $a_i$
edges to $x_i$, and each of its vertices has degree $k$ in $G$.

By construction, the resulting graph $G$ is simple and bipartite,
with the terminals and original path vertices in one part and the
leaves and subdivision vertices in the other. The argument preceding
\eqref{eq:count} shows that $G$ has no nontrivial $k$-divisible
subgraph. With $tm$ terms, $rt$ coordinate vertices and $k-1$
auxiliary vertices, it follows from \eqref{eq:count} that
\[
 e(G)-(k-1)v(G)=t\bigl(m-(k-1)r\bigr)-(k-1)^2.
\]
For sufficiently large $t$, the right-hand side is positive. Since
$v(G)\geq rt+k-1\geq 3$, we obtain a contradiction to (iii).
\end{proof}

\section{Explicit counterexamples for modulus six}\label{sec:examples}

Specialising the construction of Gao, Geroldinger, Wang and Zeng
\cite[Lemma~3.1 and proof of Theorem~1.1]{GGWZ-v3} to exponent $6$ gives
the following zero-sumfree sequence.
Let $e_{i1},e_{i2},e_{i3},f_i$ for $1\leq i\leq 3$, together with
$F_1,F_2,u$, be the standard unit vectors of $\Z_6^{15}$.
In products of terms, juxtaposition denotes concatenation and an
exponent denotes multiplicity. For $1\leq i\leq 3$, put
\[
\begin{split}
 z_i&=e_{i1}+e_{i2}+e_{i3}+4f_i,\\
 W_i&=z_i f_i^3\prod_{j=1}^3\bigl[e_{ij}^2(e_{ij}+f_i)^3\bigr],\\
 a_i&=e_{i2}-e_{i1}-f_i,\qquad b_i=e_{i3}-e_{i2}-f_i.
\end{split}
\]
Start with $W_1W_2W_3F_1^4F_2^4$ and append
$u-f_1-f_2-f_3-F_1-F_2$. For $i=1,2$, append $u+a_i+3F_i$,
$u+b_i+3F_i$ and two copies of $u+2F_i$. Finally append $u+a_3$
and $u+b_3$. The resulting sequence $S$ has $3\cdot19+8+11=76$
terms.

Let $S'$ be the image of $S$ under the automorphism that sends $u$ to
$u+f_1+f_2+f_3$ and fixes the other unit vectors. Thus $S'$ is also
zero-sumfree. For a vector in $\Z_6^{15}$, call the sum of its least
nonnegative coordinate representatives its weight.

Table~\ref{tab:term-weights} gives the weights of the terms in $S$
and of their images in $S'$.
\begin{table}[H]
\centering
\caption{Term counts and weights in $S$ and $S'$.}
\label{tab:term-weights}
\begin{tabular}{@{}lrrr@{}}
\toprule
Terms in $S$ & Occurrences & Weight in $S$ & Weight in $S'$\\
\midrule
Unit vectors &35&1&1\\
$e_{ij}+f_i$ &27&2&2\\
$z_i$ &3&7&7\\
$u-f_1-f_2-f_3-F_1-F_2$ &1&26&11\\
$u+a_i+3F_i,\ u+b_i+3F_i$ ($i=1,2$) &4&15&12\\
$u+2F_i$ ($i=1,2$) &4&3&6\\
$u+a_3,\ u+b_3$ &2&12&9\\
\bottomrule
\end{tabular}
\end{table}

\begin{proof}[Proof of Theorem~\ref{thm:examples}]
We take $t$ copies of $S'$ for (i) and $t$ copies of $S$ for (ii) and
(iii), on disjoint coordinate sets in each case. Thus each
concatenation is zero-sumfree. We use $15t$ coordinate vertices and
one auxiliary terminal $w$.

\begin{claim}\label{cl:multigraph}
The copies of $S'$ can be represented in a loopless multigraph with
$29t$ vertices outside the terminals.
\end{claim}

\begin{claimproof}{\ref{cl:multigraph}}
For each occurrence of a unit vector, we add a separate edge from
its coordinate vertex to $w$. For each occurrence of $e_{ij}+f_i$,
we add a separate edge between its two coordinate vertices. For a
remaining occurrence of weight $d$, we take a path $P$ on
$s=\lceil(d-2)/4\rceil$ new vertices and add $6-d_P(x)$ edges from
each vertex $x$ of $P$ to the terminals. There are
$6s-2(s-1)=4s+2$ such edges. For each coordinate, we assign as many
of these edges to its coordinate vertex as the term's least
nonnegative representative in that coordinate. Since $4s+2\geq d$
and parallel edges are allowed, we can make these assignments and
send the remaining edges to $w$. By Table~\ref{tab:term-weights},
the terms of weights $6,7,9,11,12$ in $S'$ give
$4+6+4+3+12=29$ new vertices per copy.
\end{claimproof}

\begin{claim}\label{cl:terminal-edges}
For each term of $S$ and $L\in\{26,30\}$, there is a simple bipartite
graph with $L$ edges between the terminals and six new vertices.
The degree of each coordinate vertex modulo $6$ equals the
corresponding coordinate of the term, and the six new vertices have
degrees differing by at most one.
\end{claim}

\begin{claimproof}{\ref{cl:terminal-edges}}
Let $d$ be the term's weight. By Table~\ref{tab:term-weights}, we have
$0\leq L-d\leq29$. Each term in the displayed sequence has at most
six nonzero coordinates in its block of size $15$, leaving at least
nine zero coordinates. Put $h=\lfloor(L-d)/6\rfloor\leq4$ and choose
$h$ of these zero coordinates. We list the coordinate vertices with
multiplicities given by the term's least nonnegative representatives,
add six copies of each chosen vertex, and add $L-d-6h\leq5$ copies
of $w$. The list has length $L$, and the multiplicities of the
coordinate vertices have the prescribed residues modulo $6$.

Order the list with equal entries consecutive and assign its
positions to the six new vertices in cyclic order. We join the
terminal in each position to its assigned vertex. Each terminal
occupies at most six consecutive positions, so its neighbours are
distinct. The six new degrees differ by at most one.
\end{claimproof}

\begin{claim}\label{cl:simple}
The copies of $S$ can be represented in a simple graph and in a simple
bipartite graph, using six and seven new vertices per occurrence,
respectively.
\end{claim}

\begin{claimproof}{\ref{cl:simple}}
For $L=26$, the six new vertices in Claim~\ref{cl:terminal-edges}
have degrees $5,5,4,4,4,4$. We join them by a path whose ends are
the two vertices with five terminal neighbours. For $L=30$, each
new vertex has five terminal neighbours. We add a star with these
six vertices as leaves and a new centre. Thus every vertex outside
the terminals has degree $6$. For each occurrence the terminal
edges are distinct by Claim~\ref{cl:terminal-edges}, and the other
edges form a path or a star. Since different occurrences use
disjoint new vertex sets and every edge meets a new vertex, both
graphs are simple. In the star construction the terminals and
centres form one side of a bipartition.
\end{claimproof}

Adding $29t$, $6\cdot76t$ and $7\cdot76t$ new vertices, respectively,
to the $15t+1$ terminals gives graphs of orders $44t+1$, $471t+1$
and $547t+1$. By the argument preceding \eqref{eq:count}, each graph
has no nontrivial $6$-divisible subgraph. With $76t$ terms and
$15t+1$ terminals, \eqref{eq:count} gives
$e(G)-5v(G)=76t-5(15t+1)=t-5$. The resulting sizes are $221t$,
$2356t$ and $2736t$, respectively.
\end{proof}

For $n\geq45$, put $t=\lfloor(n-1)/44\rfloor$ and let $G$ be a
multigraph as in Theorem~\ref{thm:examples}(i). Then $t\geq1$ and
$G$ has at least $45$ vertices. We add $n-44t-1$ vertices and join
each new vertex to five distinct vertices of $G$.
Since each added vertex has degree $5$, a $6$-divisible subgraph
of the resulting multigraph can use only edges of $G$. Thus we have
\[
 f(n,6)\geq221t+5(n-44t-1)=5n+\left\lfloor\frac{n-1}{44}\right\rfloor-5.
\]
It follows that $f(n,6)>5n$ for $n\geq265$ and that
$\liminf_{n\to\infty} f(n,6)/n\geq5+1/44$.

Let $G$ be a loopless multigraph of order $n\geq3$ and size greater
than $7n-4$. By the prime-power formula, we have $f(n,8)=7n-4$,
so $G$ contains a nontrivial $8$-divisible subgraph $H$. We use
vertex splitting as in Hasanvand \cite[arXiv v2, proof of Lemma~6.7]{Hasanvand}
and Berthe et al.\ \cite[arXiv v2, proof of Lemma~5]{Berthe}. After
deleting the isolated vertices of $H$, we partition the incident edges
at each remaining vertex into sets of size $8$ and replace the vertex
by one vertex for each set. Each edge joins the two split vertices
assigned to it. This gives a loopless $8$-regular multigraph $H'$
with a bijection between the edges of $H$ and those of $H'$.

By Petersen's $2$-factorisation theorem (see Bondy and Murty
\cite[Exercise~16.4.16(b)]{BM}), $H'$ decomposes into four $2$-factors.
We take any three factors and let $F$ be the subgraph of $H$
consisting of the corresponding edges. The chosen factors contain
edges since $H'$ has vertices, so $F$ is nontrivial. If
$d_H(v)=8\ell$, then the $\ell$ split vertices of $v$ each have
degree $6$ in the chosen union, and hence $d_F(v)=6\ell$. Thus
$F$ is a nontrivial $6$-divisible subgraph of $G$, and we obtain
$f(n,6)\leq7n-4$ for $n\geq3$.

\section*{Declaration on the use of AI tools}

The author used general-purpose AI tools during the research and
preparation of this manuscript. The author had studied and
independently established the connection between
Conjectures~\ref{conj:graph} and~\ref{conj:davenport} well before
the AI-assisted work reported here.

More recently, an AI tool recommended version~3 of the paper by Gao,
Geroldinger, Wang and Zeng \cite{GGWZ-v3}. From that paper the author
learned that the stronger conjecture discussed by Alon, Friedland
and Kalai \cite[Conjecture~A.5]{AFK} had been disproved and suspected
that the weaker graph conjecture was false as well. During subsequent
discussions with the author, AI identified counterexamples. The
initial proofs were lengthy and involved. Thirty rounds of
extended discussion with AI led to version~30 of the manuscript.
The author then rewrote substantial portions of that draft,
including the proof of Theorem~\ref{thm:examples} and almost all of
the Introduction.

The author supplied the mathematical background and discussion in the
Introduction. AI tools helped identify some of the references on
progress on Conjecture~\ref{conj:davenport}. The tools also located
theorem and exercise numbers in the cited works, making them easier
for the author to check. The author has verified the proofs and takes
full responsibility for the entire manuscript.

\end{document}